\documentclass[11pt]{article}
\usepackage[letterpaper,margin=1in]{geometry}
\usepackage[T1]{fontenc}
\usepackage{lmodern,microtype,amsmath,amssymb,amsthm,mathtools,booktabs,tabularx,array}
\usepackage{cite,tikz}
\usepackage[hidelinks]{hyperref}
\usepackage{fancyhdr}
\numberwithin{equation}{section}
\hypersetup{pdfauthor={Rubin Zhang and Ning Zhang},pdftitle={Exact Error Propagation and Paired Geometric Attribution in Ordered Quaternion Product Trees}}
\newtheorem{theorem}{Theorem}[section]
\newtheorem{proposition}[theorem]{Proposition}
\newtheorem{corollary}[theorem]{Corollary}

\theoremstyle{remark}
\newtheorem*{remark}{Remark}
\newcommand{\Hq}{\mathbb H}
\newcommand{\norm}[1]{\left\lVert#1\right\rVert}
\newcommand{\Rea}{\operatorname{Re}}
\newcommand{\Ima}{\operatorname{Im}}
\newcommand{\ip}[2]{\left\langle#1,#2\right\rangle}
\newcolumntype{Y}{>{\raggedright\arraybackslash}X}
\allowdisplaybreaks[2]
\title{Exact Error Propagation and Paired Geometric Attribution in Ordered Quaternion Product Trees}
\author{Rubin Zhang\thanks{Current address: Department of Mathematical and Statistical Sciences, University of Alberta, Edmonton, Alberta T6G 2G1, Canada. Email: \href{mailto:rbzhang3@163.com}{\texttt{rbzhang3@163.com}}.}
\and Ning Zhang\thanks{Corresponding author. Email: \href{mailto:nzhang2@hust.edu.cn}{\texttt{nzhang2@hust.edu.cn}}.}}
\date{\vspace{-0.3em}\small School of Mathematics and Statistics, Huazhong University of Science and Technology,\\
Wuhan, Hubei 430074, China}
\begin{document}
\maketitle\thispagestyle{plain}
\begin{abstract}
We study ordered binary products of nonzero quaternions with additive residuals at every node. We use suffix transport to obtain a recurrence. Its exact finite-error polynomial is an ordered sum over antichains. We derive sharp norm envelopes and recursions for nonlinear remainders that require only linear work. We distinguish fixed additive budgets from input-relative rounding bounds. For paired executions of the same tree, a midpoint identity gives an exact decomposition of the difference at each node and a remainder bound proportional to the local changes. We use these formulas to study rotation error. We give optimal angular intervals for Euclidean balls and an algebraic comparison test that needs no square roots. We combine incomplete residual records with bounds on unknown changes to certify strict improvement or deterioration. Exact examples and computational diagnostics show where the results apply.
\end{abstract}

\section{Introduction}
Unit quaternions represent rotations in three dimensions and are widely used in attitude determination, robot state estimation and computer graphics \cite{markley,barfoot,shoemake}. An ordered binary tree can evaluate a long product by changing the parentheses without changing the factor order. The algebraic result does not depend on this choice, but the evaluation schedule can change both local rounding errors and their global interactions. Parallel evaluation of arithmetic expressions is classical \cite{brent}. Reducing the depth does not guarantee greater accuracy.

\subsection{Background and relation to earlier work}
Classical deterministic rounding-error analysis controls local error accumulation using norm inequalities and product bounds \cite{higham}. Jolde\c{s} and Muller \cite{joldes} analyze floating-point quaternion operations, including accuracy and range problems in multiplication, reciprocal and norm computations. Rump, B\"unger and Jeannerod \cite{rumpbunger} improve bounds for scalar products in arbitrary evaluation orders and for Horner's scheme. These works deal with the errors generated by arithmetic operations; we study how specified additive residuals or their paired changes combine in a product tree. Hallman and Ipsen \cite{hallmanipsen} develop tree-specific all-orders bounds for floating-point summation. Our model is different. We study a bilinear, noncommutative product with additive residuals. Incomparable nodes can interact through multiplication. We show exactly which interactions are absent, and compare the resulting sharp envelope with the full-subset product envelope. The dependence of numerical error on the order of arithmetic operations is well documented for summation \cite{highamsum}. Probabilistic refinements use assumptions on the distribution or conditional means of rounding errors \cite{highammary,connolly}. By contrast, we make no such assumptions on the actual residuals. We keep only the ordered interactions allowed by the evaluation tree. We do not use every possible product of local magnitudes in the bound.

The algebra and matrix representations of quaternions are reviewed in \cite{zhang}. In Lie-group computations, the differential of a product transports a left-factor perturbation by the inverse adjoint action of the right factor \cite{sola,quaternion}. Rotation distances and their relation to unit quaternions are studied in \cite{hartley}. Structure preservation in geometric numerical algorithms is studied in \cite{hairer}. We use the quaternion norm and the double cover of the rotation group. We study finite additive residuals in a fixed product tree, not time integration, averaging, or infinitesimal perturbations.

Antichains are standard objects in the combinatorics of partially ordered sets \cite{stanley}. Reverse propagation through evaluation graphs is also central to algorithmic differentiation \cite{griewank,baydin}. Our paired decomposition uses an exact bilinear midpoint identity instead of a differential. This gives a finite difference even when a midpoint is zero. Approximate arithmetic, including homomorphic arithmetic \cite{ckks,costache}, provides an example in which changing a primitive can alter both its own residual and the residuals of later operations.

\subsection{Main results}
The results address three related questions. First, in relative coordinates, the residual polynomial is indexed by antichains of the ancestor order. This gives sharp norm envelopes, linear-work remainder recursions, and a precise structural comparison for fixed additive budgets. Second, a bilinear midpoint identity decomposes a finite change between two executions and gives a difference-adaptive remainder bound. Third, the quaternion representation of rotations converts these bounds to optimal angular intervals for Euclidean balls and an exact algebraic test for strict improvement using partial records.

The analysis deals with nonzero inputs in $\mathbb H$ and allows correlated residuals. The budgets may be specified independently of the execution or found from local error analysis or observation. We distinguish these cases explicitly in Section 3. Section 6 studies comparison when some residual changes are missing. Section 8 gives numerical checks and explains what they show.

\section{The residual model and exact antichain expansion}
Let $T$ be a finite ordered full binary tree with leaves $q_1,\ldots,q_n\in\Hq\setminus\{0\}$, $n\ge1$, listed from left to right. Node $v$ covers a consecutive leaf interval $[a(v),b(v)]$. Write
\[
Q_v=q_{a(v)}\cdots q_{b(v)},\qquad Q=Q_r,
\]
where $r$ is the root. The left and right children of an internal node $v$ are written as $L$ and $R$ when the parent is clear. The actual leaf and internal node outputs satisfy
\begin{equation}\label{eq:model}
 X_i=q_i+\eta_i,\qquad X_v=X_LX_R+\eta_v.
\end{equation}
The residual $\eta_v$ is the additive error introduced relative to the product of the actual child outputs. It may depend on any data or operations used in the execution. We do not assume that the actual node outputs are nonzero. Only the ideal inputs and their products must be nonzero.

We use right-relative coordinates
\[
\xi_v=Q_v^{-1}X_v-1,\qquad \delta_v=Q_v^{-1}\eta_v.
\]
An expansion of \eqref{eq:model} gives
\begin{equation*}
\xi_v=Q_R^{-1}\xi_LQ_R+\xi_R+(Q_R^{-1}\xi_LQ_R)\xi_R+\delta_v.
\end{equation*}
Define the ideal suffix $S_b=q_{b+1}\cdots q_n$ with $S_n=1$ and transport to the root reference coordinates by
\begin{equation}\label{eq:transport}
z_v=S_{b(v)}^{-1}Q_v^{-1}X_vS_{b(v)},\qquad
t_v=S_{b(v)}^{-1}\delta_vS_{b(v)}.
\end{equation}
Since $S_{b(L)}=Q_RS_{b(v)}$ and $S_{b(R)}=S_{b(v)}$, we have
\begin{equation}\label{eq:z}
z_i=1+t_i,\qquad z_v=z_Lz_R+t_v.
\end{equation}
In particular, $z_r=Q^{-1}X_r=1+\xi_r$. The Euclidean quaternion norm satisfies $\norm{xy}=\norm{x}\norm{y}$. Hence
\begin{equation}\label{eq:isometry}
\norm{t_v}=\norm{\delta_v}=\frac{\norm{\eta_v}}{\norm{Q_v}}.
\end{equation}
Conjugation by a nonzero quaternion in $\mathbb H$ preserves the scalar part and rotates the vector part. We use this property in the norm bounds below. General matrix products need different bounds for inverses and conjugation.

\begin{theorem}\label{thm:antichain}
Let $\mathcal A(T)$ consist of all antichains in the ancestor order of $T$, including the empty antichain. For $A\in\mathcal A(T)$, define $t_A$ to be the product of $t_v$, $v\in A$, ordered from left to right by their leaf intervals; put $t_\varnothing=1$. Then
\begin{equation}\label{eq:anti}
 z_r=\sum_{A\in\mathcal A(T)}t_A.
\end{equation}
The degree of the expansion is at most $n$.
\end{theorem}
\begin{proof}
For a leaf, the two antichains are the empty set and the singleton leaf, giving $1+t_i$. At an internal node $v$, the only antichain containing $v$ is $\{v\}$. Every antichain not containing $v$ splits uniquely into an antichain of each child subtree. All intervals of the left antichain precede those of the right antichain. So the sum of their ordered products is $z_Lz_R$ by induction. Adding $t_v$ gives \eqref{eq:z}. The leaf intervals of members of an antichain are disjoint and nonempty, so the degree cannot exceed $n$.
\end{proof}

For the subtree $T_v$, let $L_v=\sum_{w\in T_v}t_w$ and let $H_{2,v}$ be the sum of its antichain terms of degree two. At a leaf, $H_{2,i}=0$. At an internal node,
\begin{equation*}
 L_v=L_L+L_R+t_v,\qquad H_{2,v}=H_{2,L}+H_{2,R}+L_LL_R.
\end{equation*}
Let $h_v=z_v-1$. Subtracting the linear part in \eqref{eq:z} shows that
\[
h_v-L_v=(h_L-L_L)+(h_R-L_R)+h_Lh_R.
\]
The exact first-order remainder at the root is thus the sum of $h_Lh_R$ over all internal nodes. Each antichain of size at least two is included at the unique lowest common ancestor at which its members split into the two child subtrees. The expansion identifies the possible interactions. The recursions compute their contributions without expanding all terms.

\section{Sharp nonlinear remainder bounds and angular certificates}
\begin{theorem}\label{thm:bound1}
Suppose $\norm{t_v}\le\epsilon_v$ with $\epsilon_v\ge0$, and let $\sigma_v=\sum_{w\in T_v}\epsilon_w$. Set $B_i=\epsilon_i$ and $D_i=C_{3,i}=0$ at the leaves. At internal nodes, define
\begin{align*}
 B_v&=B_L+B_R+B_LB_R+\epsilon_v,\\
 D_v&=D_L+D_R+B_LB_R,\\
 C_{3,v}&=C_{3,L}+C_{3,R}+\sigma_LD_R+D_L\sigma_R+D_LD_R.
\end{align*}
Then
\begin{equation}\label{eq:envelopes}
\begin{aligned}
 \norm{z_v-1}&\le B_v,\\
 \norm{z_v-1-L_v}&\le D_v=B_v-\sigma_v,\\
 \norm{z_v-1-L_v-H_{2,v}}&\le C_{3,v}.
\end{aligned}
\end{equation}
All three bounds are attainable in the model with only the given local norm bounds. With $\sigma=\sigma_r$,
\begin{equation}\label{eq:expbound}
D_r\le e^\sigma-1-\sigma\le\tfrac12\sigma^2 e^\sigma,
\qquad C_{3,r}\le\tfrac16\sigma^3e^\sigma.
\end{equation}
\end{theorem}
\begin{proof}
Apply norm multiplicativity and the triangle inequality to the antichain expansion. Replacing each $t_w$ by its scalar bound $\epsilon_w$ gives a nonnegative polynomial. Its nonconstant terms sum to $B_v$, its terms of degree at least two sum to $D_v$, and those of degree at least three sum to $C_{3,v}$. The first two recursions follow by splitting antichains at the children. A cross term of degree at least three either has degree one on the left and at least two on the right, degree at least two on the left and one on the right, or degree at least two on both sides. These disjoint cases give the three cross terms in the recursion for $C_{3,v}$. This also gives nonnegative evaluation rules instead of subtracting nearly equal bounds.

For sharpness, even for fixed nonzero ideal inputs, choose $\eta_v=Q_v\epsilon_v$ at each node, with $\epsilon_v$ viewed as a real quaternion. Then $t_v=\epsilon_v$ and all terms are nonnegative real numbers, so the three inequalities become equalities. Finally the sum of the scalar products over antichains of size $k$ is bounded by the sum over all $k$-element subsets of nodes, which is at most $\sigma^k/k!$. Summing over $k\ge2$ or $k\ge3$ and comparing with the exponential series gives \eqref{eq:expbound}.
\end{proof}
The bounds are sharp for the quaternion norm, not for the rotation angle. The same-sign real example attaining the bounds produces radial drift, but no rotation error after normalization. If leaf bounds are all at most $\varepsilon$ and internal bounds at most $\rho$, allowing every subset gives the shape-independent bound $(1+\varepsilon)^n(1+\rho)^{n-1}-1$. For nonunit inputs the relative bound in \eqref{eq:isometry}, not an absolute residual bound, must be used.

\subsection{Quantitative gain over full-subset envelopes}
Let $U=\prod_{v\in T}(1+\epsilon_v)-1$, and set $D_{\mathrm{all}}=U-\sigma$. This is the shape-independent bound that retains every product of two or more distinct node budgets. The next result quantifies the improvement, including its dependence on parenthesization.
\begin{theorem}\label{thm:gain}
Let $u\prec v$ denote strict ancestry. For fixed nonnegative additive budgets in the transported coordinates,
\begin{equation}\label{eq:gain}
 D_{\mathrm{all}}-D_r\ge \sum_{u\prec v}\epsilon_u\epsilon_v.
\end{equation}
Under the common scaling $\epsilon_v=\tau \omega_v$, the coefficient of $\tau^2$ in the gap is exactly $\sum_{u\prec v}\omega_u\omega_v$.
\end{theorem}
\begin{proof}
The scalar antichain polynomial in Theorem~\ref{thm:bound1} is a sub-polynomial of the full-subset product, with nonnegative coefficients. The missing degree-two subsets are precisely the comparable pairs. All higher-degree missing terms are nonnegative.
\end{proof}
\begin{corollary}\label{cor:depthgain}
If leaves are exact and all $m=n-1$ internal budgets equal $\rho$, the degree-two coefficient of $D_r$ as a polynomial in $\rho$ is
\begin{equation}\label{eq:depthgain}
 \binom m2-\sum_{v\ {\rm internal}}\operatorname{depth}(v).
\end{equation}
For $m\ge1$, write $m=2^h-1+m_*$, where $h=\lfloor\log_2(m+1)\rfloor$ and $0\le m_*<2^h$. The minimum coefficient is zero, attained by a chain, and the maximum is
\[
 \binom m2-\sum_{d=0}^{h-1}d2^d-hm_*.
\]
\end{corollary}
\begin{proof}
An internal node of depth $d$ has $d$ strict internal ancestors. Thus the number of incomparable internal pairs is given by \eqref{eq:depthgain}. In a chain every internal pair is comparable and $D_r=0$ to all orders. Maximizing the coefficient is the classical problem of minimizing internal path length \cite[Sec.~2.3.4.5]{knuth}. At most $2^d$ nodes occupy depth $d$; the minimum is realized by filling the shallowest levels, then $m_*$ positions at depth $h$, and making every remaining child position a leaf.
\end{proof}
For $n=128$, the perfect balanced tree has coefficient $7359$ rather than $8001$ for the full-subset bound. The comparison holds at fixed budgets. The extremal calculation uses the classical internal path-length result.

\subsection{Additive and input-relative budgets}\label{sec:budgets}
Theorem~\ref{thm:gain} compares envelopes built from the same list of specified relative-to-ideal magnitudes $\epsilon_v$. In particular, for unit ideal leaves, an absolute additive bound $\norm{\eta_v}\le\epsilon_v$ independent of the sizes of the computed children has this interpretation. For nonunit inputs one divides the absolute bound by $\norm{Q_v}$. Some approximate-arithmetic primitives admit such absolute bounds under additional parameter and input hypotheses; these must be established for the primitive in question. A floating-point multiplication, in contrast, commonly gives a bound relative to its actual operands.

\begin{proposition}\label{prop:relative}
Assume the leaves have bounds $\norm{t_i}\le\epsilon_i$ and each internal node satisfies
\[
 \norm{\eta_v}\le\rho_v\norm{X_L}\norm{X_R},\qquad \rho_v\ge0.
\]
A valid a priori envelope is
\begin{equation}\label{eq:relative}
 1+B_r=\prod_{i\ \mathrm{leaf}}(1+\epsilon_i)
             \prod_{v\ \mathrm{internal}}(1+\rho_v).
\end{equation}
For exact leaves and a common $\rho_v=\rho$, this envelope is $(1+\rho)^{n-1}-1$ for $B_r$, independently of the tree shape. It is sharp for this input-relative residual model.
\end{proposition}
\begin{proof}
By norm multiplicativity and \eqref{eq:isometry},
\[
 \norm{t_v}\le\rho_v\norm{z_L}\norm{z_R}
 \le\rho_v(1+B_L)(1+B_R).
\]
Taking this last quantity as the additive budget in Theorem~\ref{thm:bound1} gives $1+B_v=(1+\rho_v)(1+B_L)(1+B_R)$. Induction gives \eqref{eq:relative}. For equality choose $t_i=\epsilon_i$ and $t_v=\rho_v z_Lz_R$ as nonnegative real quaternions, recursively, and invert the transport in \eqref{eq:transport}. This produces admissible residuals with $z_v=1+B_v$.
\end{proof}
In the standard direct Hamilton multiplication estimate one may take $\rho=2\gamma_4$ with $\gamma_4=4u/(1-4u)$, subject to the usual floating-point assumptions (see Section 8). So the comparable-pair deficit at fixed additive budgets does not imply a smaller uniform a priori bound for binary64 multiplication. Observed residual norms still provide valid fixed budgets for diagnostic analysis of that particular execution. We make no assertion that the multiplicative envelope is attained by actual floating-point data.

\paragraph{A fixed-grid arithmetic model.}
A concrete setting for an input-independent absolute budget is fixed-point evaluation with exact wide accumulators and one rounding per output coordinate. Let the grid spacing be $h=2^{-f}$, with sufficient integer and accumulator bits to prevent overflow or saturation. If the exact Hamilton product of the stored children is rounded to the nearest grid point in each of its four coordinates, then
\[
 \norm{\eta_v}^2\le 4(h/2)^2=h^2.
\]
For unit ideal leaves the local relative-to-ideal budget is therefore $h$, independent of child magnitudes. Input rounding, if present, satisfies the same four-coordinate bound and must be included at the leaves. This model does not cover intermediate rounding, overflow, or saturation. It is an arithmetic specification, not an assertion about a particular device.
For illustration, with $f=15$, $n=4096$ and zero leaf budgets, the sum of internal budgets is $\sigma=4095h\simeq0.12497$. The full-subset envelope is $(1+h)^{4095}-1\simeq0.13311$ and its nonlinear remainder is about $0.00814$, or $6.52\%$ of the linear budget. In a chain the remainder is zero, while the perfect balanced tree has remainder about $0.00810$, obtained by the recurrence of Theorem~\ref{thm:bound1}. These are bounds at specified budgets, not measurements of realized error. For general unit inputs rounded to the same grid, take the leaf budgets to be $h$ as well. At the same $n$ and $f$, $\sigma=8191h\simeq0.24997$. The full-subset, balanced-tree and chain nonlinear remainder bounds are about $0.03401$, $0.03391$ and $0.01629$, respectively. Thus the structural reduction remains visible even with input quantization, although the chain remainder no longer vanishes. The model assumes enough integer bits for the predicted magnitude bound; it is not a claim of safe operation in a saturating 16-bit format.

\subsection{Noncommutativity and local monotonicity}
The first-order transport in \eqref{eq:transport} preserves the norm of a single relative residual. It changes its imaginary direction. Thus the squared norm of the sum of first-order imaginary terms contains signed pairwise inner products, which may reinforce or cancel. For two purely imaginary quaternions $t_u,t_v$, their product is
\[
 t_ut_v=-\ip{t_u}{t_v}+t_u\times t_v.
\]
The dot product gives a radial contribution and the ordered cross product gives a tangential contribution. By Theorem~\ref{thm:antichain}, such an explicit product of residuals occurs only when the nodes are incomparable in the ancestor order.

For four leaves with zero leaf residuals, a balanced tree has error $t_{12}+t_{34}+t_r+t_{12}t_{34}$; a left-associated tree has only the sum of its three internal residuals, as predicted by Corollary~\ref{cor:depthgain}; see Figure~\ref{fig:trees}.
\begin{figure}[htbp]
\centering
\begin{tikzpicture}[scale=.95,every node/.style={font=\small},level distance=8mm]
\begin{scope}[xshift=-2.55cm]
\node[draw,circle,inner sep=2pt] (a) at (0,0) {$r$};
\node[draw,circle,fill=blue!12,inner sep=2pt] (b) at (-.8,-.85) {$12$};
\node[draw,circle,fill=blue!12,inner sep=2pt] (c) at (.8,-.85) {$34$};
\draw (a)--(b) (a)--(c);\node (d) at (-1.2,-2.0) {$1$};\node (e) at (-.4,-2.0) {$2$};\node (f) at (.4,-2.0) {$3$};\node (g) at (1.2,-2.0) {$4$};
\draw (b)--(d) (b)--(e) (c)--(f) (c)--(g);
\draw[blue!65!black,dashed,thick] (b)--(c);
\node at (0,-2.65) {\footnotesize Balanced: $t_{12}t_{34}$ occurs};
\end{scope}
\begin{scope}[xshift=2.55cm]
\node[draw,circle,inner sep=2pt] (a) at (.5,0) {$r$};
\node[draw,circle,fill=gray!15,inner sep=2pt] (b) at (0,-.65) {$123$};
\node[draw,circle,fill=gray!15,inner sep=2pt] (c) at (-.5,-1.35) {$12$};
\node (d) at (-.9,-2) {$1$};\node (e) at (-.1,-2) {$2$};\node (f) at (.8,-1.35) {$3$};\node (g) at (1.35,-.65) {$4$};
\draw (a)--(b) (a)--(g) (b)--(c) (b)--(f) (c)--(d) (c)--(e);
\node at (.2,-2.65) {\footnotesize No incomparable internal pair};
\end{scope}
\end{tikzpicture}
\caption{With exact leaves, the two highlighted internal nodes of the balanced tree form an antichain; internal nodes of a left-associated tree are comparable.}
\label{fig:trees}
\end{figure}
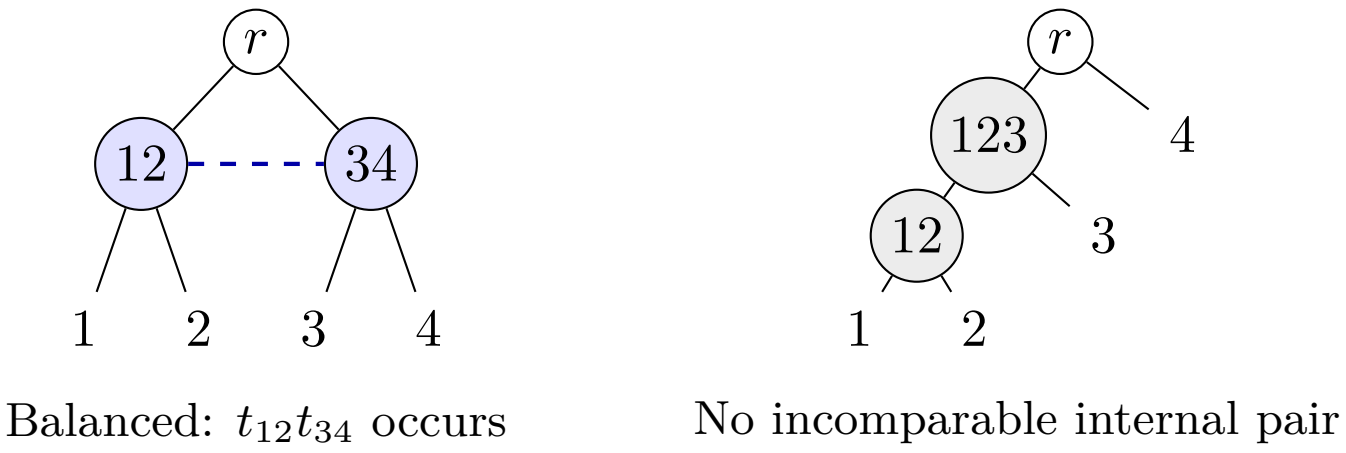
\begin{remark}
Take three ideal leaves equal to $1$ in a left-associated tree, with zero leaf residuals and internal residuals $ai,-ai$, $a>0$. The root is $1$. Halving the first residual while fixing the second changes the root to $1-ai/2$, with rotation error $2\arctan(a/2)>0$. Thus reducing one residual can destroy cancellation even when the nonlinear remainder vanishes. The example lies in a commutative subalgebra.
\end{remark}

\subsection{Optimal angular intervals from error balls}
For $z=s+u\ne0$, where $s\in\mathbb R$ and $u\in\mathbb R^3$ is its imaginary part, the geodesic angle between the ideal rotation and the rotation represented by the normalized actual output is
\begin{equation}\label{eq:angle}
 \theta(z)=2\operatorname{atan2}(\norm u,|s|)\in[0,\pi].
\end{equation}
The normalized relative quaternion represents this relative rotation, and $z/\norm z$ and $-z/\norm z$ represent the same rotation \cite{quaternion}.
\begin{theorem}\label{thm:ball}
Let $\norm{z-c}\le \varrho_0<\norm c$ and define
\[
 \alpha=\operatorname{atan2}(\norm{\Ima c},|\Rea c|),\qquad
 \gamma=\arcsin(\varrho_0/\norm c).
\]
Then $z\ne0$ and
\begin{equation}\label{eq:interval}
 2\max(0,\alpha-\gamma)\le\theta(z)\le2\min(\pi/2,\alpha+\gamma).
\end{equation}
Both endpoints are attainable given only the given Euclidean ball information.
\end{theorem}
\begin{proof}
The ball does not contain zero. For a unit vector $w$ making an angle $\beta$ with $c$, a positive ray through $w$ meets the ball only if $\beta<\pi/2$. Its minimum distance from $c$ is $\norm c\sin\beta$, attained at $\norm c\cos\beta\,w$. So the directions meeting the ball form exactly the spherical cap of angular radius $\gamma$ about $c/\norm c$. Half the angle in \eqref{eq:angle} is the distance on the unit sphere to the nearer of the two real-axis poles. It is a 1-Lipschitz function of the spherical distance and takes values in $[0,\pi/2]$. Its extremal values in the cap are attained by moving on a great circle toward the nearer pole or toward the equator, with truncation if either is reached. This proves \eqref{eq:interval} and the endpoint assertion.
\end{proof}
By Theorem~\ref{thm:bound1}, valid choices of $(c,\varrho_0)$ are $(1+L_r,D_r)$ and $(1+L_r+H_{2,r},C_{3,r})$. Without directional information one may take $(1,B_r)$ if $B_r<1$, giving the familiar $\theta\le2\arcsin B_r$. If the ball contains zero, its information alone cannot certify normalization. If an actual output is known to be nonzero, the trivial interval $[0,\pi]$ remains valid. For two executions, an upper angle bound strictly below the lower angle bound of the baseline certifies improvement. Overlapping intervals do not certify failure. Endpoint optimality is relative to the ball, not a claim that every point of the ball is realized by the original residual constraints.

\section{Exact paired attribution}
Compare two executions indexed by $j=0,1$ of the same tree, with identical ideal inputs. For any quantity $f$, write $\Delta f=f^{(1)}-f^{(0)}$. Define the midpoint $M_v=(X_v^{(0)}+X_v^{(1)})/2$.
\begin{theorem}\label{thm:midpoint}
Set $A_r=\Lambda_r=1$ and propagate two quaternion factors from every parent $v$ to its children by
\begin{equation*}
 A_L=A_v,\quad \Lambda_L=M_R \Lambda_v,\qquad
 A_R=A_vM_L,\quad \Lambda_R=\Lambda_v.
\end{equation*}
Then the exact difference of root outputs is
\begin{equation}\label{eq:delta}
 \Delta X_r=\sum_{v\in T} A_v\Delta\eta_v \Lambda_v.
\end{equation}
The factors and contributions can be computed in $O(n)$ quaternion operations.
\end{theorem}
\begin{proof}
Bilinearity of multiplication gives the exact identity
\begin{align*}
 X_L^{(1)}X_R^{(1)}-X_L^{(0)}X_R^{(0)}
 &=\Delta X_L M_R+M_L\Delta X_R.
\end{align*}
The mixed terms cancel without changing the order of the factors. Thus
\begin{equation}\label{eq:mid}
 \Delta X_v=\Delta X_L M_R+M_L\Delta X_R+\Delta\eta_v.
\end{equation}
Multiplying on the left and right by the parent factors and substituting the child formulas recursively gives \eqref{eq:delta}. At each leaf $\Delta X_i=\Delta\eta_i$. There are $2n-1$ nodes, and the work per node is constant.
\end{proof}
The right factors $\Lambda_v$ retain the order of multiplication along the path. By multiplicativity, the norm of a contribution in \eqref{eq:delta} is exactly $\norm{A_v}\norm{\Delta\eta_v}\norm{\Lambda_v}$. Midpoints may be zero without creating a singularity. Exchanging the executions leaves the midpoints unchanged and reverses the sign of every term.

This is a symmetric algebraic allocation of the finite difference, not a unique causal attribution. Changing the implementation of one node can also change the residuals of its ancestors because their actual inputs have changed. Contributions of such ancestors cannot automatically be omitted. A subtree with the same actual inputs and identical deterministic operations, including all fixed parameters, has identical outputs and residuals in both executions.

\subsection{Relative coordinates and a difference remainder}
For each execution use the relative coordinates $z_v^{(j)},t_v^{(j)}$ of \eqref{eq:transport}, and set
\[
 d_v=t_v^{(1)}-t_v^{(0)},\qquad m_v=(z_v^{(1)}+z_v^{(0)})/2.
\]
Since \eqref{eq:z} holds for both executions, the same midpoint recursion, with $m_v$ instead of $M_v$, gives factors $p_v,\lambda_v$ such that
\begin{equation}\label{eq:normdelta}
 \Delta z_r=\sum_v p_vd_v\lambda_v.
\end{equation}
These factors are initialized at $1$ at the root and propagated by the same ordered rule. The contribution $p_vd_v\lambda_v$ is also $Q^{-1}A_v\Delta\eta_v \Lambda_v$, as follows by substituting the relative coordinate changes at each node into \eqref{eq:mid}. Let $\mathcal R^{(j)}=z_r^{(j)}-1-\sum_v t_v^{(j)}$. Then
\[
 \Delta\mathcal R=\Delta z_r-\sum_v d_v=\sum_v(p_vd_v\lambda_v-d_v).
\]
Suppose the local norm budgets in each execution are $\epsilon_v^{(j)}$ and compute $B_v^{(j)}$ by Theorem~\ref{thm:bound1}. Put $\bar B_v=(B_v^{(0)}+B_v^{(1)})/2$. For node $v$, denote by $\operatorname{sib}(v)$ the siblings encountered along its path to the root and set
\begin{equation*}
 G_v=\prod_{w\in\operatorname{sib}(v)}(1+\bar B_w),\qquad W_v=G_v-1.
\end{equation*}
These quantities can be computed in one traversal using $G_r=1,W_r=0$ and, for a child $u$ of $v$ with sibling $w$,
\[
 G_u=G_v(1+\bar B_w),\qquad W_u=W_v+G_v\bar B_w.
\]
\begin{theorem}\label{thm:diff}
Under the given budgets,
\begin{equation}\label{eq:diffbound}
 \norm{\Delta\mathcal R}\le\sum_v W_v\norm{d_v},\qquad
 \norm{p_vd_v\lambda_v}\le G_v\norm{d_v}.
\end{equation}
In particular the difference remainder vanishes if all local changes vanish. Both bounds are attainable for suitable nonnegative scalar residuals, with the local changes of one sign.
\end{theorem}
\begin{proof}
Every midpoint sibling factor satisfies $\norm{m_w-1}\le\bar B_w$. In $p_vd_v\lambda_v$, expand each ordered sibling factor as $1+(m_w-1)$. The term selecting all identities is $d_v$. The other terms have total norm at most $\norm{d_v}\bigl(\prod_w(1+\bar B_w)-1\bigr)$. This gives the first bound by summing over $v$, and retaining the identity term gives the second. The scalar recursions evaluate these products without expanding them. For sharpness take ideal leaves equal to one, nonnegative real residuals equal to their budgets in both executions, and second-execution budgets at least as large as the first at each node. Then all contributing terms are nonnegative and both inequalities are equalities.
\end{proof}
This sharpness example applies to norm envelopes, not about the maximal rotation angle. In contrast to the independent remainder bound $D_r^{(0)}+D_r^{(1)}$, \eqref{eq:diffbound} shrinks with the changes $d_v$. Neither bound need dominate the other on arbitrary inputs, so their minimum can be used. If directions are unknown, the bound $\norm{d_v}\le\epsilon_v^{(0)}+\epsilon_v^{(1)}$ is available but can be conservative.

\section{Exact signed attribution of rotation-error energy}
Write $z_r^{(j)}=s_j+u_j\ne0$ and define the energy
\[
 E_j=\sin^2(\theta(z_r^{(j)})/2)=\frac{\norm{u_j}^2}{s_j^2+\norm{u_j}^2}.
\]
This is strictly increasing as a function of the rotation angle on $[0,\pi]$. Set $S_j=s_j^2$, $U_j=\norm{u_j}^2$ and $\mathcal D=\norm{z_r^{(0)}}^2\norm{z_r^{(1)}}^2>0$. Put $\bar S=(S_0+S_1)/2$, $\bar U=(U_0+U_1)/2$ and define the four-vector
\[
 w=\bigl(-\bar U(s_0+s_1),\ \bar S(u_0+u_1)\bigr).
\]
\begin{theorem}\label{thm:energy}
With $\mathcal C_v=p_vd_v\lambda_v$ as in \eqref{eq:normdelta},
\begin{equation}\label{eq:energy}
 E_1-E_0=\sum_{v\in T}\mathfrak a_v,\qquad \mathfrak a_v=\frac{\ip{w}{\mathcal C_v}}{\mathcal D}.
\end{equation}
Exchanging the two executions reverses the sign of each contribution. The sum is exact for finite errors, provided both roots are nonzero.
\end{theorem}
\begin{proof}
The numerator of $E_1-E_0$ with common denominator $\mathcal D$ is $S_0U_1-S_1U_0=\bar S\Delta U-\bar U\Delta S$. Also, $\Delta U=(u_0+u_1)\cdot\Delta u$ and $\Delta S=(s_0+s_1)\Delta s$. Thus the numerator equals $\ip{w}{\Delta z_r}$; substitute \eqref{eq:normdelta}. The midpoint quantities and denominator are invariant under the exchange, while $\mathcal C_v$ changes sign.
\end{proof}
A positive $\mathfrak a_v$ contributes to an increase of the energy under this allocation, and a negative $\mathfrak a_v$ contributes to a decrease. Contributions may be aggregated over disjoint node groups, for example modified nodes, their ancestors, and all remaining nodes. This exact allocation retains radial changes and tangential changes. It is not the effect of independently removing node $v$.

To isolate a directional mechanism, suppose $u_0\ne0$ and write $\Delta u=\mu u_0/\norm{u_0}+u_\perp$, with $u_\perp\perp u_0$. Then
\[
 \norm{u_1}^2-\norm{u_0}^2=2\norm{u_0}\mu+\mu^2+\norm{u_\perp}^2.
\]
Even when $\mu<0$, the tangential norm increases if the squared orthogonal update and the squared axial update dominate the negative cross term. If the scalar coordinate also changes, the energy formula rather than this tangential-norm comparison determines the change of angle.

\section{Certification with incomplete node records}
Assume that the baseline relative root $z_0$ is known, that $d_v$ is known on a set of nodes $J$, and that valid bounds $\norm{d_v}\le\kappa_v$ are available at the other nodes. The budgets for both executions are still required to compute $G_v,W_v$. Define
\begin{equation}\label{eq:partial}
 c=z_0+\sum_{v\in J}d_v,\qquad
 \varrho=\sum_{v\in J}W_v\norm{d_v}+\sum_{v\notin J}G_v\kappa_v.
\end{equation}
Theorem~\ref{thm:diff} gives $\norm{z_1-c}\le\varrho$. Bounds on the norms in this formula may be replaced by valid upper bounds. If the input records themselves are uncertain, their errors and the transport errors must be included in the radius.
\begin{theorem}\label{thm:compare}
Let $z_0=s_0+u_0\ne0$ and write $c=c_s+c_u$. Define the nonnegative real numbers
\[
 X=c_s^2\norm{u_0}^2,\qquad Y=\norm{c_u}^2s_0^2,\qquad Z=\varrho^2\norm{z_0}^2.
\]
If
\begin{equation}\label{eq:cert}
 X>Y+Z,\qquad (X-Y-Z)^2>4YZ,
\end{equation}
then all $z_1$ in the ball are nonzero and satisfy $\theta(z_1)<\theta(z_0)$. The same test with $X,Y$ exchanged certifies strict deterioration. If neither test succeeds, no direction of change is asserted by this certificate.
\end{theorem}
\begin{proof}
For any $z$ define $f(z)=|\Rea z|\norm{u_0}-\norm{\Ima z}|s_0|$. For nonzero $z$, its sign determines whether the angle in \eqref{eq:angle} is smaller or larger than the baseline angle, including the endpoint cases $0,\pi$. Since absolute value and norm are 1-Lipschitz, Cauchy--Schwarz yields
\[
 |f(z)-f(c)|\le\norm{z_0}\norm{z-c}.
\]
Thus $f(c)>\varrho\norm{z_0}$ gives a positive sign throughout the ball, excluding zero. This inequality is equivalent to $\sqrt X>\sqrt Y+\sqrt Z$, which, by nonnegativity, is equivalent to \eqref{eq:cert}. The negative sign follows by exchanging $X,Y$.
\end{proof}
For exact rational $z_0,c$ and a rational upper bound on $\varrho$, the test uses only rational arithmetic. With uncertain input coordinates one must use valid enclosures (in particular, a lower bound on the favorable term and upper bounds on adverse terms). Theorem~\ref{thm:ball} also gives explicit angle intervals.

\begin{corollary}\label{cor:optimalcompare}
Suppose $\varrho<\norm c$. The improvement test in Theorem~\ref{thm:compare} is necessary and sufficient for strict improvement at every point of the ball. The analogous deterioration test is necessary and sufficient for strict deterioration throughout the ball.
\end{corollary}
\begin{proof}
Let $\beta=\theta(z_0)/2$, and let $\alpha,\gamma$ be as in Theorem~\ref{thm:ball}, with $\varrho_0=\varrho$. The largest possible half-angle is $\min(\pi/2,\alpha+\gamma)$. It is strictly less than $\beta$ if and only if $\beta-\alpha>\gamma$. Since both half-angles lie in $[0,\pi/2]$, this is equivalent to $\norm c\norm{z_0}\sin(\beta-\alpha)>\varrho\norm{z_0}$. The left side is $\sqrt X-\sqrt Y$, giving exactly \eqref{eq:cert}. The lower endpoint of the interval gives the reverse assertion in the same way.
\end{proof}

Failure of the comparison test does not imply that the candidate fails to improve. A valid $\kappa_v$ must not be inferred from a historical observed maximum without a supporting bound.

\subsection{An incomplete-record comparison with a nonzero remainder}
Consider a balanced four-leaf tree with ideal leaves $1$ and no leaf residuals. Denote its two nonroot internal nodes by $v_1,v_2$. In the baseline let $t_{v_1}^{(0)}=ai$, $t_{v_2}^{(0)}=t_{\mathrm{root}}^{(0)}=0$, where $0<a<1/10$. In the candidate only $t_{v_1}^{(1)}=ai/2$ is observed; the other nonroot internal residual is unknown with $\norm{t_{v_2}^{(1)}}\le b$, and the root residual is known to vanish. The candidate root is not supplied. The available bounds give $W_{v_1}=b/2$, $G_{v_2}=1+3a/4$, so \eqref{eq:partial} gives
\[
 c=1+(a/2)i,\qquad \varrho=ab/4+(1+3a/4)b=(1+a)b.
\]
For the known baseline $z_0=1+ai$, the strict comparison condition is $a/2>(1+a)b\sqrt{1+a^2}$. In particular, $b\le a/4$ is enough uniformly for all directions of the unobserved residual in the given range of $a$. This conclusion uses only the known change and a bound on the unknown one, not its realized value or a high-precision candidate root. If $b=a$, the same available information is compatible with both improvement ($t_{v_2}^{(1)}=0$) and deterioration ($t_{v_2}^{(1)}=ai$, giving $z_1=1-a^2/2+3ai/2$). Thus a wider uncertainty budget can make a definitive comparison impossible. For rational $a,b$ the certificate is exact using Theorem~\ref{thm:compare}.

\section{Examples and limits of identifiability}\label{sec:examples}
\begin{remark}
Even with exact root outputs of two executions and exact norms of a selected local residual in both executions, the contribution of that node in Theorem~\ref{thm:midpoint} need not be identifiable.\par
Take the tree $((1,1),1)$ with zero leaf residuals. Let $\kappa=10^{-6}$ and choose the two internal residuals as in Table~\ref{tab:nonident}; each entry is multiplied by $\kappa$.
\begin{table}[htbp]
\centering
\caption{Two residual models with the same root outputs and selected-node residual norms. The symbols $i,j$ are quaternion units.}\label{tab:nonident}
\begin{tabular}{@{}lcc@{}}\toprule
 Residual & Model I & Model II\\\midrule
 Selected node, execution 0 & $2i-j$ & $2i-j$\\
 Selected node, execution 1 & $1.8i+0.1j$ & $-1.8i+0.1j$\\
 Root, execution 0 & $j$ & $j$\\
 Root, execution 1 & $j$ & $3.6i+j$\\\bottomrule
\end{tabular}
\end{table}
Both models have the same roots $1+2\kappa i$ and $1+\kappa(1.8i+1.1j)$. Both reduce the selected residual norm from $\sqrt5\kappa$ to $\sqrt{3.25}\kappa$. The imaginary squared norm still increases from $4\kappa^2$ to $4.45\kappa^2$, with the scalar coordinate fixed. In Model I the selected node gives the whole root difference. In Model II its change is $\kappa(-3.8i+1.1j)$ and the ancestor residual change is $3.6\kappa i$. Thus the two contributions differ even though all the specified combined information is identical.
\end{remark}
The example establishes non-identifiability within the given additive-residual model.

\section{Computational implementation and arithmetic checks}
The formulas require only a constant number of tree passes. First compute ideal suffixes from right to left and ideal node products in postorder. In postorder, form the actual local residuals from \eqref{eq:model}, transport them via \eqref{eq:transport}, and compute the linear and quadratic sums and scalar envelopes. For paired computations, propagate midpoint factors and path gains in preorder, accumulate the contributions in \eqref{eq:normdelta} and, if desired, the scores in \eqref{eq:energy}. With incomplete records, compute \eqref{eq:partial} and apply Theorem~\ref{thm:compare}. Direct storage is $O(n)$ quaternions and scalar values; the method uses $O(n)$ arithmetic operations, not a bound on the bit complexity of exact rational arithmetic. No enumeration of antichains or correction subsets is required.

\begin{table}[htbp]
\centering\small
\caption{Arithmetic identity checks. The exact cases use rational arithmetic; the high-precision cases use 80 decimal digits. All tests are synthetic.}\label{tab:checks}
\begin{tabularx}{\linewidth}{@{}Yrr@{}}\toprule
 Test & Single execution & Paired executions\\\midrule
 Exact rational cases &48&48\\
 Exact assertions passed &384&240\\
 High-precision cases &160&80\\
 Maximum number of leaves (high precision)&129&129\\
 Maximum root identity discrepancy &$4.824\cdot10^{-80}$&$2.160\cdot10^{-80}$\\
 Maximum energy sum discrepancy &--&$1.870\cdot10^{-82}$\\\bottomrule
\end{tabularx}
\end{table}
Table~\ref{tab:checks} summarizes the arithmetic checks. They include balanced, left-associated, right-associated and other ordered tree shapes. The rational checks compare exact quantities or squared norm inequalities; the high-precision checks use numerical tolerances. The single-execution tests include 156 cases for which the error ball does not contain zero and the observed angles lie in the certified interval; four cases correctly fail the requirement that the output be nonzero. Additional checks cover sharpness, the second- and third-order scaling, the local counterexample and the geometric endpoints. The paired high-precision runs pass all 400 fixed assertions. With all first-order changes available, the comparison certifies improvement in 26 cases and deterioration in 36, while giving no conclusion in 18. When random subsets of changes are observed and the missing changes are bounded using the sum of the two local budgets, none of these 80 cases can be certified. This negative result shows that useful certification may need much tighter local bounds.

These tests check arithmetic identities and their implementations. They do not use directed-rounded interval arithmetic. Rigorous numerical implementations can use outward rounding or exact arithmetic \cite{moore,rump}. In particular, using 80 decimal digits is not the same as directed rounding. The supplementary archive contains the synthetic test programs and their CSV/JSON records. 

\subsection{Illustration with binary64 products}\label{sec:float}
The earlier tests use synthetic residuals. We also examine residuals produced by floating-point arithmetic. We use the direct Hamilton formula with 16 binary64 products and 12 additions or subtractions per node, evaluating each signed four-term coordinate from left to right, without fused multiply-add. Without overflow and underflow, the standard local product-error analysis \cite{higham} gives, for actual child quaternions $x,y$,
\[
 \norm{\operatorname{fl}(xy)-xy}\le 2\gamma_4\norm x\norm y,
 \qquad \gamma_4=\frac{4u}{1-4u},\quad u=2^{-53}.
\]
Each coordinate is a signed dot product, with each term perturbed by at most $\gamma_4$ in relative magnitude; Cauchy--Schwarz bounds the sum of absolute products by $\norm x\norm y$, and there are four coordinates. Proposition~\ref{prop:relative} gives the matching uniform a priori envelope. Here we use observed residuals as fixed budgets. The resulting direction-sensitive bounds describe an execution but do not predict its error.

For each of $n=33,129,513$, we generate 12 independent synthetic trajectories by drawing four normal coordinates per leaf and normalizing in binary64 (seed 20261202). We take the represented binary64 numbers themselves as the ideal leaves, so there is no leaf residual; no claim is made that the stored inputs have exact unit norm. The same trajectories are evaluated by a left-associated tree and recursive midpoint splitting. At each node the actual binary64 result and its actual children are converted to 80-decimal-digit arithmetic to compute the local residual, the reference product, and the suffix transports. We compare three diagnostic bounds on the root angle: $2\arcsin U$ (full-subset norm envelope), $2\arcsin B_r$ (tree norm envelope), and the upper endpoint of Theorem~\ref{thm:ball} with center $1+L_r$ and radius $D_r$. All relevant radii do not contain zero.

\begin{table}[htbp]
\centering\small
\caption{Binary64 diagnostic example: median measured angle and three angular upper bounds (units of $10^{-15}$ rad), and median remainder ratio. The directional column is the upper endpoint of Theorem~\ref{thm:ball}. Each row contains 12 trajectories.}\label{tab:float}
\begin{tabular}{@{}rlrrrrr@{}}\toprule
$n$&Tree&Angle&Full bound&Tree bound&Directional&$D_r/D_{\rm all}$\\\midrule
33 & Left & 0.723 & 5.22 & 5.22 & 0.723 & 0.000\\
33 & Balanced & 0.599 & 5.09 & 5.09 & 0.599 & 0.790\\
129 & Left & 1.571 & 20.51 & 20.51 & 1.571 & 0.000\\
129 & Balanced & 1.243 & 20.58 & 20.58 & 1.243 & 0.920\\
513 & Left & 2.165 & 80.82 & 80.82 & 2.165 & 0.000\\
513 & Balanced & 2.719 & 81.58 & 81.58 & 2.719 & 0.973\\
\bottomrule\end{tabular}
\end{table}
The remainder vanishes for the left-associated evaluations. For the balanced cases the relative reduction decreases with length. At binary64 error levels the quadratic remainder is tiny relative to the first-order norm envelope; the directional interval shows cancellation. With every realized local residual known, the root can also be reconstructed exactly by \eqref{eq:z} in linear work. Obtaining all local records may cost as much as computing a reference product. Thus the complete-record experiment is a numerical check of the identities, not evidence of a cheaper accuracy-certification algorithm. All 72 outputs agree with the directional enclosure to the given absolute checking tolerance $10^{-72}$. Arithmetic diagnostics use 80 decimal digits rather than outward rounding. The script and complete records (including a threshold illustration) are provided as supplementary files.

\section*{Data and code availability}
The synthetic arithmetic verification programs, recorded results, and binary64 experiment with its complete records are provided as supplementary research material. The proofs and examples are self-contained. The accompanying source package includes the numerical records used in the tables and the programs that generated them.

\section*{Disclosure of generative AI use}
ChatGPT was used to assist with literature review, language editing, manuscript organization and
computational code development. The authors reviewed the content and take full responsibility for the final manuscript.

\end{document}